\documentclass[11pt]{amsart}

\usepackage[T1]{fontenc}
\usepackage{lmodern}
\usepackage{amsmath,amssymb,amsthm}
\usepackage{enumitem}
\usepackage[letterpaper,textwidth=6in,textheight=8.75in,centering]{geometry}
\usepackage[hidelinks]{hyperref}

\theoremstyle{plain}
\newtheorem{theorem}{Theorem}[section]
\newtheorem{proposition}[theorem]{Proposition}
\newtheorem{lemma}[theorem]{Lemma}
\newtheorem{corollary}[theorem]{Corollary}
\theoremstyle{definition}
\newtheorem{definition}[theorem]{Definition}
\newtheorem{example}[theorem]{Example}

\numberwithin{equation}{section}
\newcommand{\lean}[1]{\mbox{\normalfont\ttfamily\small\fontseries{lc}\selectfont #1}}
\newcommand{\leansep}{,\nobreak\hskip 0pt plus 1fil\penalty1000\hskip 0pt plus -1fil\hskip .4em plus .3em minus .1em\relax}
\ExplSyntaxOn
\bool_new:N \l__natfun_lean_first_bool
\cs_new_protected:Npn \leanlist #1
  {
    \bool_set_true:N \l__natfun_lean_first_bool
    \clist_map_inline:nn {#1}
      {
        \bool_if:NTF \l__natfun_lean_first_bool
          { \bool_set_false:N \l__natfun_lean_first_bool }
          { \leansep }
        \lean {##1}
      }
  }
\ExplSyntaxOff

\author{Arnaud Mayeux}
\address{University of Wisconsin--Madison, Madison, WI, USA}
\email{mayeux@wisc.edu}
\author{Anna Szumowicz}
\address{Jagiellonian University, Faculty of Mathematics and Computer Science, Krak\'ow, Poland}
\email{anna.szumowicz@uj.edu.pl}


\begin{document}

\title[An additive basis for natural functions]{An additive basis for natural functions}

\begin{abstract}
A natural function is a map $\mathbb{Z}_{>0}\to\mathbb{Z}_{>0}$ defined by an
expression in $1$ and a variable $n$ with addition, multiplication and
exponentiation. A tower is $n$ or $U^T$, where $U\neq 1$ is a natural function and
$T$ is a tower. We prove that the natural functions that are not a sum of two natural
functions are exactly the finite products of towers, and that every natural function
is, uniquely up to order, a sum of such products: under addition, the natural
functions form the free commutative semigroup on the finite products of towers. This
answers Question~(ii) of Mayeux [Proc.\ Bulg.\ Acad.\ Sci.\ 78 (2025)] on a
canonical form. It also proves Conjectures~1 and~2 of
Gurevi\v{c} [Trans.\ Amer.\ Math.\ Soc.\ 336 (1993)] on $+$-prime functions.
\end{abstract}

\maketitle

\section{Introduction}\label{sec:intro}

\subsection{Natural functions and their atoms}

A \emph{natural function} is a function $\mathbb Z_{>0}\to\mathbb Z_{>0}$ defined by
an expression built from the constant $1$ and a variable $n$ by addition,
multiplication and exponentiation; the term comes from~\cite{mayeux2024}. These are
the restrictions to $\mathbb Z_{>0}$ of Skolem's exponential
functions~\cite{skolem1956,vddrieslevitz1984}. Natural functions are compared as
functions, so $(n+1)^2$ and $n\cdot n+n+n+1$ are the same element of the set
$\mathcal N$ of natural functions. A natural function is \emph{$+$-atomic}, or an
\emph{atom}, if it is not the sum of two natural functions. This paper determines the
atoms and shows that every natural function is a sum of atoms in exactly one way.

The answer involves towers. The \emph{towers} form the smallest subset of $\mathcal N$
that contains $n$ and contains $U^T$ whenever $U\in\mathcal N\setminus\{1\}$ and $T$
is a tower. Let $\mathcal B$ be the set of finite products $T_1\cdots T_k$ of towers,
$k\ge0$, the empty product being $1$. For instance $n$, $2^n$, $(n+1)^n$ and
$(n+1)^{n^n}$ are towers.

\begin{theorem}[\leanlist{Main.addAtomic\_iff\_isBasis, Main.exists\_basisSum\_unique}]
\label{thm:A}
\leavevmode
\begin{enumerate}[label=\textup{(\arabic*)}]
\item A natural function is $+$-atomic if and only if it lies in $\mathcal B$.
\item Every $f\in\mathcal N$ can be written as $f=b_1+\dots+b_r$ with $r\geq 1$ and
  $b_i\in\mathcal B$. If also $f=b'_1+\dots+b'_s$ with $s\ge1$ and
  $b'_j\in\mathcal B$, then $r=s$ and $b'_j=b_{\sigma(j)}$ for a permutation $\sigma$
  of $\{1,\dots,r\}$.
\end{enumerate}
\end{theorem}

Thus $\mathcal B$ is a free basis of the commutative semigroup $(\mathcal N,+)$: under
addition, the natural functions form the free commutative semigroup on $\mathcal B$.
Uniqueness concerns the summands, not their factorizations into towers. For example,
$(n+1)^{n+1}=n\,(n+1)^n+(n+1)^n$ is the decomposition of $(n+1)^{n+1}$ into atoms.
Theorem~\ref{thm:A} answers Question~(ii) of~\cite{mayeux2024}, which asks for a
canonical form for natural functions analogous to the unique representation of
polynomials as sums of monomials: the elements of $\mathcal B$ play the role of the
monomials.

\begin{corollary}[\leanlist{Main.pow\_addAtomic, Main.pow\_input\_addAtomic}]\label{cor:B}
Let $f,g\in\mathcal N$ with $g$ nonconstant and $+$-atomic. Then $f^g$ is $+$-atomic.
In particular, $n\mapsto f(n)^n$ is $+$-atomic for every $f\in\mathcal N$.
\end{corollary}

For a natural expression $e$, let $e_{\mathbb R}\colon\mathbb R_{>0}\to\mathbb R_{>0}$
be the function that $e$ defines on the positive reals, with $a^b=\exp(b\log a)$. By
Macintyre's transfer (Theorem~\ref{thm:wil-M}), $e_{\mathbb R}$ depends only on the
natural function defined by~$e$.

\begin{corollary}[\leanlist{Main.basis\_linearIndependent}]\label{cor:linind}
Let $b_1,\dots,b_k\in\mathcal B$ be distinct, and let $e_i$ be a natural expression
defining $b_i$. Then $(e_1)_{\mathbb R},\dots,(e_k)_{\mathbb R}$ are linearly
independent over $\mathbb R$.
\end{corollary}

\subsection{History}

Tarski asked whether the usual identities for $1$, $+$, $\cdot$ and exponentiation
derive every identity that holds in the positive integers; see the survey of Burris
and Yeats~\cite{burrisyeats2004}. Wilkie~\cite{wilkie2000} answered this negatively,
and in doing so introduced the normal forms used below.
Gurevi\v{c}~\cite[pp.~8--9]{gurevic1993} considered the functions on
$\mathbb R_{>0}^m$ defined by terms in $m$ variables and positive integer constants
with addition, multiplication and exponentiation, for any $m\ge1$. He called such a
function \emph{$+$-prime} if it is not a sum, observed that every function is a sum of $+$-primes of the form
$u\prod_jg_j^{h_j}$, with $u$ a monic monomial and each $h_j\ne1$ $+$-prime, and
conjectured~\cite[p.~9]{gurevic1993} that (1)~every such product is $+$-prime and
(2)~distinct $+$-primes are linearly independent over $\mathbb R$. He proved both for
terms whose exponentiation bases are restricted, as Henson and
Rubel~\cite{hensonrubel1984} had done for a smaller class, and van den Dries and
Levitz~\cite{vddrieslevitz1984} proved the first conjecture for one-variable terms
whose exponents are the variable or constants (see~\cite[p.~9]{gurevic1993}).
Berarducci and Mamino~\cite{berarduccimamino2022} study the additively irreducible
Skolem functions.

By~\cite[Proposition~4]{gurevic1993}, it suffices to prove both conjectures in one
variable. In one variable, Gurevi\v{c}'s functions are the functions $e_{\mathbb R}$,
and by Macintyre's transfer (Theorem~\ref{thm:wil-M}), $e_{\mathbb R}$ is $+$-prime
in his sense if and only if the natural function defined by $e$ is an atom. His first
conjecture is solved in Theorem~\ref{thm:A}(1): if $h\ne1$ is an atom, then $h$ is a nonempty product of
towers, so $g^h$ is $1$ or a tower by Lemma~\ref{lem:nt-tower-power}, and
$u\prod_jg_j^{h_j}\in\mathcal B$.
Corollary~\ref{cor:linind} solves his second conjecture. Thus both conjectures hold in any number of variables.
Proposition~\ref{prop:nt-expansion} below is essentially his observation; what is new
is that every element of $\mathcal B$ is an atom and that sums of atoms are unique. We
are not aware of an earlier proof of either conjecture in this generality. Alsulami, Jackson and Kinyon~\cite{ajk2026} give a modern account
of Wilkie's normal forms.

\subsection{Method and inputs}

Section~\ref{sec:nt} shows by induction that every natural function is a sum of
elements of $\mathcal B$. For the converse, Section~\ref{sec:wil} constructs, following
Wilkie~\cite[\S2]{wilkie2000}, an injective additive and multiplicative map
$P\colon\mathcal N\to\mathbb N[X_0,X_1,\dots]$ that sends every element of
$\mathcal B$ to a coefficient-one monomial; then $b=G+H$ with $b\in\mathcal B$ would give
$1=P(b)(1,1,\dots)=P(G)(1,1,\dots)+P(H)(1,1,\dots)\ge2$. The proofs use two results
from the literature: Wilkie's algebraic independence
theorem~\cite[Theorem~4.4 and \S5.1]{wilkie2000} (Theorem~\ref{thm:wil-I}) and
Macintyre's transfer from $\mathbb Z_{>0}$ to $\mathbb R_{>0}$~\cite{macintyre1981}
(Theorem~\ref{thm:wil-M}).

\emph{Formalization.} Theorem~\ref{thm:A}, Corollaries~\ref{cor:B}
and~\ref{cor:linind}, and the two inputs (the first for the enumeration fixed in
Section~\ref{sec:wil}) are formalized in
Lean~4~\cite{lean4} with Mathlib~\cite{mathlib2020}
(\url{https://github.com/SPCL-basis/SPCL-basis}); the formal main theorems carry no
hypotheses. Both inputs are proved in Lean, so the formal proof uses no external
results beyond Mathlib. Headers name the declarations, relative to \texttt{Natfunbasis}.

\section{Natural functions and towers}\label{sec:nt}

Throughout, $\mathbb N=\{0,1,2,\dots\}$ and $\mathbb Z_{>0}=\{1,2,3,\dots\}$.

\begin{definition}[\leanlist{UnaryExpr, UnaryExpr.eval}]
\label{def:nt-expressions}
The \emph{natural expressions} are the terms generated from the constant $1$ and the
variable $n$ by three binary operations: if $e,d$ are natural expressions, so are
$(e+d)$, $(e\cdot d)$ and $(e^{d})$. For $m\in\mathbb Z_{>0}$ the \emph{value} $e(m)$
is defined by $1(m)=1$, $n(m)=m$, $(e+d)(m)=e(m)+d(m)$, $(e\cdot d)(m)=e(m)d(m)$ and
$(e^d)(m)=e(m)^{d(m)}$.
\end{definition}

\begin{definition}[\leanlist{NaturalFunction, NaturalFunction.ofExpr}]
A \emph{natural function} is a function $f\colon\mathbb Z_{>0}\to\mathbb Z_{>0}$ such
that $f(m)=e(m)$ for all $m$, for some natural expression $e$; we say that $e$
\emph{defines} $f$. The set of natural functions is $\mathcal N$; two natural
functions are equal when they are equal as functions. We write $1$ for the constant
function $1$ and $n$ for the identity function.
\end{definition}

Different expressions may define the same function, for instance $(n^{n})^{n}$ and
$n^{n\cdot n}$. If $e$ and $d$ define $f$ and $g$, then $(e+d)$, $(e\cdot d)$ and
$(e^{d})$ define $f+g$, $fg$ and $f^g\colon m\mapsto f(m)^{g(m)}$.

\begin{lemma}[\leanlist{NaturalFunction.apply\_pos, NaturalFunction.pow\_one\_function,
NaturalFunction.one\_pow\_function, NaturalFunction.pow\_add\_function,
NaturalFunction.pow\_mul\_function, NaturalFunction.pow\_ne\_one}]\label{lem:nt-basic}
Let $f,g,h\in\mathcal N$.
\begin{enumerate}[label=\textup{(\alph*)}]
\item $f(m)\ge1$ for all $m\in\mathbb Z_{>0}$.
\item $f^1=f$, $1^f=1$, $f^{g+h}=f^gf^h$ and $f^{gh}=(f^g)^h$.
\item If $f\ne1$, then $f^g\ne1$.
\end{enumerate}
\end{lemma}

\begin{proof}
(a) By induction on an expression defining $f$. (b) These identities hold pointwise.
(c) Choose $m$ with $f(m)\ne1$; then $f(m)\ge2$ by (a), and $f(m)^{g(m)}\ge f(m)\ge2$.
\end{proof}

\begin{definition}[\leanlist{NaturalFunction.AddAtomic, NaturalFunction.Nonconstant}]
A natural function $f$ is \emph{$+$-atomic} if there are no $g,h\in\mathcal N$ with
$f=g+h$. It is \emph{nonconstant} if $f(m)\ne f(m')$ for some
$m,m'\in\mathbb Z_{>0}$.
\end{definition}

\begin{example}[\leanlist{NaturalFunction.one\_addAtomic, NaturalFunction.input\_addAtomic,
Examples2.base\_not\_addAtomic, Examples2.ex\_d\_two\_not\_addAtomic}]
\label{ex:nt-atoms}
The functions $1$ and $n$ are $+$-atomic: $1=g+h$ or $n=g+h$ would give
$1=g(1)+h(1)\ge2$. The function $(n+1)^1=n+1$ is not $+$-atomic, although its
exponent $1$ is; so the nonconstancy hypothesis of Corollary~\ref{cor:B} cannot be
omitted. Neither can atomicity of the exponent: $2^{n+1}=2^n\cdot2=2^n+2^n$.
\end{example}

\begin{definition}[\leanlist{IsTower, IsBasis}]\label{def:nt-tower}
The set of \emph{towers} is the smallest subset $\mathcal T\subseteq\mathcal N$ such
that $n\in\mathcal T$, and $U^{T}\in\mathcal T$ whenever $U\in\mathcal N$, $U\ne1$ and
$T\in\mathcal T$. The set $\mathcal B$ consists of the finite products $T_1\cdots T_k$
of towers, $k\ge0$; the empty product is $1$.
\end{definition}

Clearly $1\in\mathcal B$, towers lie in $\mathcal B$, and $\mathcal B$ is closed under
products.

\begin{definition}[\leanlist{BasisSum, BasisSum.value, BasisSum.Valid}]
A \emph{$\mathcal B$-expansion} of $f\in\mathcal N$ is a finite sequence
$(b_1,\dots,b_r)$ with $r\ge1$, $b_i\in\mathcal B$ and $f=b_1+\dots+b_r$.
\end{definition}

If $(b_i)_{i\le r}$ and $(b'_j)_{j\le s}$ are $\mathcal B$-expansions of $f$ and $g$,
then their concatenation is one of $f+g$, and $(b_ib'_j)_{i,j}$ is one of $fg$.

\begin{lemma}[\leanlist{BasisSum.tower\_pow\_of\_nonempty\_basis\_product}]
\label{lem:nt-tower-power}
Let $U\in\mathcal N$ with $U\ne1$, and let $T_1,\dots,T_k$ be towers, $k\ge1$. Then
$U^{T_1\cdots T_k}$ is a tower.
\end{lemma}

\begin{proof}
Put $S=T_2\cdots T_k$ ($S=1$ if $k=1$). By Lemma~\ref{lem:nt-basic}(b),
$U^{T_1\cdots T_k}=(U^{S})^{T_1}$, and $U^S\ne1$ by Lemma~\ref{lem:nt-basic}(c).
\end{proof}

\begin{proposition}[\leanlist{exists\_basisSum}]
\label{prop:nt-expansion}
Every natural function has a $\mathcal B$-expansion.
\end{proposition}

\begin{proof}
By induction on the construction of a natural expression $e$ defining $f$
(Definition~\ref{def:nt-expressions}). The cases $e=1,n$ are clear, and sums
and products were treated above. Let $e=(e_1^{e_2})$, so $f=f_1^{f_2}$ where $f_1,f_2$
have $\mathcal B$-expansions. If $f_1=1$ then $f=1\in\mathcal B$. Otherwise let
$(b_1,\dots,b_s)$ be a $\mathcal B$-expansion of $f_2$; then
$f=f_1^{b_1}\cdots f_1^{b_s}$ by Lemma~\ref{lem:nt-basic}(b). If $b_j=1$, then
$f_1^{b_j}=f_1$ has a $\mathcal B$-expansion; otherwise $f_1^{b_j}$ is a tower by
Lemma~\ref{lem:nt-tower-power}. The product of these expansions is a
$\mathcal B$-expansion of $f$.
\end{proof}

\begin{corollary}[\leanlist{isBasis\_of\_addAtomic}]
\label{cor:nt-atoms-in-B}
Every $+$-atomic natural function belongs to $\mathcal B$.
\end{corollary}

\begin{proof}
If $(b_1,\dots,b_r)$ is a $\mathcal B$-expansion of an atom $f$, then $r=1$, since
otherwise $f=b_1+(b_2+\dots+b_r)$.
\end{proof}

\section{Wilkie normal forms}\label{sec:wil}

We develop, in one variable, the normal forms of Wilkie~\cite[\S2]{wilkie2000}. For
$a>0$ and $b\in\mathbb R$ put $a^{b}=\exp(b\log a)$. The only facts about
exponentiation used are the laws
\begin{equation}\label{eq:wil-laws}
(aa')^{b}=a^{b}a'^{b},\quad a^{b+b'}=a^{b}a^{b'},\quad (a^{b})^{b'}=a^{bb'},
\quad a^{m}=a\cdots a\ \ (m\in\mathbb N)
\end{equation}
for $a,a'>0$ and $b,b'\in\mathbb R$. The function $e_{\mathbb R}$ is given by the
recursion of Definition~\ref{def:nt-expressions} with $n$ replaced by
$x\in\mathbb R_{>0}$; clearly $e_{\mathbb R}(m)=e(m)$ for $m\in\mathbb Z_{>0}$.

Let $\mathbb Z[X]=\mathbb Z[X_0,X_1,\dots]$, $\mathbb Z[X_{\le k}]=\mathbb
Z[X_0,\dots,X_k]$, and let $\mathbb N[X]$, $\mathbb N[X_{\le k}]$ be the subsemirings of
polynomials with coefficients in $\mathbb N$. For $A\in\mathbb Z[X]$, $c(A)$ is the
constant coefficient, and $k(A)$ is the least $k$ with $A\in\mathbb Z[X_{\le k}]$. A
\emph{coefficient-one monomial} is a product $X^\alpha=\prod_iX_i^{\alpha_i}$. As
in~\cite[\S1]{wilkie2000}, $\rho\in\mathbb Z[X_{\le k}]$ is \emph{positive} if
$\rho>0$ on the open orthant $O_k=\mathbb R_{>0}^{k+1}$.

\subsection{Admissible bases and positive factorization}

\begin{definition}[\leanlist{Wilkie.IsAdmissibleIrreducible, Wilkie.NonconstantMonomial}]
\label{def:wil-admissible}
For $k\in\mathbb N$, let $\mathcal A_k$ be the set of positive
$\rho\in\mathbb Z[X_{\le k}]$ that are irreducible in $\mathbb Z[X_{\le k}]$ and are
not one of the variables $X_0,\dots,X_k$. Let $\mathcal M_k$ be the set of
nonconstant coefficient-one monomials in $X_0,\dots,X_k$. Put
$\mathcal A=\bigcup_k\mathcal A_k$ and $\mathcal M=\bigcup_k\mathcal M_k$.
\end{definition}

These are Wilkie's $P_{1+k}$ and $M_{1+k}$~\cite[\S2]{wilkie2000} in one variable, with
$y_1=X_0$ and $x_j=X_j$. Since irreducibility and positivity are preserved when
variables are added, $\mathcal A_k\subseteq\mathcal A_{k+1}$. Elements of $\mathcal A$
may have negative coefficients, like $X_0^2-X_0+1$, a factor of $X_0^3+1$.

\begin{lemma}[\leanlist{Wilkie.exists\_classified\_positive\_irreducible\_factorization}]
\label{lem:wil-positive-factors}
Let $k\in\mathbb N$ and $A\in\mathbb N[X_{\le k}]\setminus\{0,1\}$. Then
$A=\pi_1\cdots\pi_r$ with $r\ge1$, where each $\pi_i$ is either a variable $X_j$
\textup{(}$0\le j\le k$\textup{)} or an element of $\mathcal A_k$.
\end{lemma}

\begin{proof}
In the unique factorization domain $R=\mathbb Z[X_{\le k}]$, write
$A=\varepsilon\varphi_1\cdots\varphi_r$ with $r\ge1$, $\varepsilon=\pm1$ and
$\varphi_i$ irreducible; $r\ge1$ since $A\ne\pm1$. As $A>0$ on $O_k$, no $\varphi_i$
vanishes on the connected set $O_k$, so $\varphi_i$ has a constant sign
$\varepsilon_i$ there. Then $\pi_i=\varepsilon_i\varphi_i$ is positive and irreducible,
and evaluating at $(1,\dots,1)$ gives $\varepsilon\varepsilon_1\cdots\varepsilon_r=1$.
A positive irreducible that is $\pm X_j$ is $X_j$; otherwise $\pi_i\in\mathcal A_k$.
\end{proof}

For each $A\in\mathbb N[X]\setminus\{0,1\}$ we fix such a factorization
$A=\pi_1\cdots\pi_r$ with $k=k(A)$, and for $A=1$ we take $r=0$.

\subsection{Wilkie enumerations and generators}

\begin{definition}[{\cite[2.2--2.5]{wilkie2000}} in one variable;
\leanlist{Wilkie.GeneratorSequence, Wilkie.equalityDerivability}]\label{def:wil-enumeration}
A \emph{Wilkie enumeration} is a sequence $((p_l,q_l))_{l\ge1}$ of pairs in
$\mathbb Z[X]$ such that:
\begin{enumerate}
\item[(E1)] for every $k\in\mathbb N$, $p_{k+1}=X_0$ or $p_{k+1}\in\mathcal A_{k'}$,
  and $q_{k+1}\in\mathcal M_{k''}$, for some $k',k''\le k$;
\item[(E2)] for all $k,k'\in\mathbb N$, $\rho\in\mathcal A_k$ and
  $\mu\in\mathcal M_{k'}$, there is $l\ge1$ with $p_l=\rho$ and $q_l=\mu$;
\item[(E3)] for all $k\ge1$ and $\mu\in\mathcal M_k$, there is $l\ge1$ with
  $p_l=X_0$ and $q_l=\mu$;
\item[(E4)] for all $k\le l$, if $p_k=p_l$ and $q_k=q_l$, then $k=l$.
\end{enumerate}
\end{definition}

In~\cite[2.2--2.5]{wilkie2000}, (E2)--(E4) are stated with derivability in Wilkie's
theory $\mathrm{EXP}^*$; for exponentiation-free equations this means validity in
$\mathbb Z_{>0}$, and a polynomial vanishing on $\mathbb Z_{>0}^m$ is zero, so these
conditions become the literal equalities above.

\begin{lemma}[\leanlist{Wilkie.canonicalGeneratorSequence,
Wilkie.enumeratedEntry\_target\_injective, Wilkie.enumeratedEntry\_target\_surjective}]
\label{lem:wil-enumeration-exists}
There is a Wilkie enumeration $l\mapsto(p_l,q_l)$ that is a bijection from
$\mathbb Z_{>0}$ onto $\Omega=(\{X_0\}\cup\mathcal A)\times\mathcal M$.
\end{lemma}

\begin{proof}
For $t=(\beta,\mu)\in\Omega$ choose $s(t)\in\mathbb N$ with
$\beta\in\{X_0\}\cup\mathcal A_{s(t)}$ and $\mu\in\mathcal M_{s(t)}$. The set $\Omega$
is countable. The \emph{fillers} $F=\{(X_0,X_0^m):m\ge1\}$ are infinitely many pairs
with $s=0$. Fix an injection $\kappa\colon\Omega\setminus F\to\mathbb N$ and an
injection $\nu\colon\mathbb N^2\to\mathbb N$ with $\nu(a,b)\ge b$. Then
$\iota(t)=2\nu(\kappa(t),s(t))+2$ is injective on $\Omega\setminus F$, even, and
$\iota(t)-1\ge s(t)$. Its complement $I$ in $\mathbb Z_{>0}$ contains the odd numbers;
fix a bijection $m\mapsto l_m$ from $\mathbb Z_{>0}$ onto $I$. Put $(p_l,q_l)=t$ if
$l=\iota(t)$, and $(p_l,q_l)=(X_0,X_0^m)$ if $l=l_m$. This is a bijection
$\mathbb Z_{>0}\to\Omega$: surjectivity gives (E2) and (E3), injectivity gives (E4),
and (E1) holds because $s(t)\le\iota(t)-1$ and the fillers have $s=0$.
\end{proof}

\emph{From now on we fix this enumeration.} For $\beta\in\{X_0\}\cup\mathcal A$ and
$\mu\in\mathcal M$, let $\ell(\beta,\mu)$ be the unique $l$ with
$(p_l,q_l)=(\beta,\mu)$.

\begin{definition}[{\cite[2.6--2.7]{wilkie2000}};
\leanlist{Wilkie.GeneratorSequence.realTau, Wilkie.canonicalRealCoordinates}]
\label{def:wil-generators}
For $x>0$ and $l\ge1$, put
$\tau_l(x)=p_l\bigl(x,\tau_1(x),\dots,\tau_{l-1}(x)\bigr)^{q_l(x,\tau_1(x),\dots,\tau_{l-1}(x))}$.
By (E1), $p_l,q_l\in\mathbb Z[X_{\le l-1}]$, so this is a recursion, and
$\tau_l(x)>0$ by induction because $p_l$ is positive. Write
$\tau(x)=(x,\tau_1(x),\tau_2(x),\dots)$ and $\rho(\tau(x))$ for the value of
$\rho\in\mathbb Z[X]$ at $X_0=x$, $X_l=\tau_l(x)$. Thus
\begin{equation}\label{eq:wil-tau}
\tau_l(x)=p_l(\tau(x))^{\,q_l(\tau(x))}\qquad(l\ge1,\ x>0).
\end{equation}
A polynomial $\rho\in\mathbb N[X]$ \emph{represents}
$F\colon\mathbb R_{>0}\to\mathbb R$ if $F(x)=\rho(\tau(x))$ for all $x>0$.
\end{definition}

\subsection{Normal forms}

\begin{definition}\label{def:wil-pow}
Let $A,B\in\mathbb N[X]\setminus\{0\}$, let $A=\pi_1\cdots\pi_r$ be the fixed
factorization, and write $B=c(B)+\mu_1+\dots+\mu_s$ with $\mu_j\in\mathcal M$, each
nonconstant monomial of $B$ repeated according to its coefficient. For a factor $\pi$
of $A$ and $\mu\in\mathcal M$, put $\lambda(\pi,\mu)=\ell(\pi,\mu)$ if
$\pi\in\{X_0\}\cup\mathcal A$, and $\lambda(X_l,\mu)=\ell(p_l,q_l\mu)$ if $l\ge1$. Set
\[
\operatorname{Pow}(A,B)=A^{c(B)}\cdot \operatorname{Mon}(A,B),\qquad
\operatorname{Mon}(A,B)=\prod_{i=1}^{r}\prod_{j=1}^{s}X_{\lambda(\pi_i,\mu_j)}.
\]
The coefficient-one monomial $\operatorname{Mon}(A,B)$ is nonconstant if and only if
$A\ne1$ and $B$ is not constant.
\end{definition}

\begin{theorem}[Power identity, after the proof of {\cite[Theorem~2.8]{wilkie2000}}]
\label{thm:wil-power-identity}
For all $A,B\in\mathbb N[X]\setminus\{0\}$ and $x>0$,
$A(\tau(x))^{B(\tau(x))}=\operatorname{Pow}(A,B)(\tau(x))$.
\end{theorem}

\begin{proof}
If $A=1$, both sides equal $1$. Otherwise fix $x>0$. For every factor $\pi$ of $A$
and every $\mu\in\mathcal M$,
\begin{equation}\label{eq:wil-cell}
\pi(\tau(x))^{\mu(\tau(x))}=\tau_{\lambda(\pi,\mu)}(x).
\end{equation}
If $\pi\in\{X_0\}\cup\mathcal A$, this is \eqref{eq:wil-tau}. If $\pi=X_l$ with
$l\ge1$, then by \eqref{eq:wil-tau}, \eqref{eq:wil-laws} and the first case applied to
$(p_l,q_l\mu)$,
\[
\tau_l(x)^{\mu(\tau(x))}=\bigl(p_l(\tau(x))^{q_l(\tau(x))}\bigr)^{\mu(\tau(x))}
=p_l(\tau(x))^{(q_l\mu)(\tau(x))}=\tau_{\ell(p_l,q_l\mu)}(x).
\]
Since each $\pi_i(\tau(x))>0$, \eqref{eq:wil-laws} and \eqref{eq:wil-cell} give
\[
A(\tau(x))^{B(\tau(x))}=A(\tau(x))^{c(B)}\prod_{j=1}^{s}\prod_{i=1}^{r}
\pi_i(\tau(x))^{\mu_j(\tau(x))}
=\operatorname{Pow}(A,B)(\tau(x)).\qedhere
\]
\end{proof}

\begin{theorem}[Normal forms, after {\cite[Theorem~2.8]{wilkie2000}};
\leanlist{NormalForm.canonicalRaw, NormalForm.canonicalRaw\_represents\_real,
NormalForm.ExpressionNormalizerAssembly.NonconstantPowerStep.raw\_nonzero,
NormalForm.ExpressionNormalizerAssembly.NonconstantPowerStep.raw\_pow\_of\_nonconstant,
NormalForm.ExpressionNormalizerAssembly.NonconstantPowerStep.normalize\_monomial}]
\label{thm:wil-normal-form}
There is a map $e\mapsto N(e)$ from natural expressions to
$\mathbb N[X]\setminus\{0\}$ such that $N(e)$ represents $e_{\mathbb R}$ for every $e$,
and
\begin{enumerate}[label=\textup{(\alph*)}]
\item $N(1)=1$, $N(n)=X_0$, $N(e+d)=N(e)+N(d)$ and $N(e\cdot d)=N(e)N(d)$;
\item if $N(d)$ is a nonconstant coefficient-one monomial and $N(e)\ne1$, then so is
  $N(e^d)$.
\end{enumerate}
\end{theorem}

\begin{proof}
Define $N$ by (a) and $N(e^d)=\operatorname{Pow}(N(e),N(d))$. By induction on $e$,
$N(e)\ne0$, and $N(e)$ represents $e_{\mathbb R}$, since evaluation at $\tau(x)$ is a
ring homomorphism and
$(e^d)_{\mathbb R}(x)=N(e)(\tau(x))^{N(d)(\tau(x))}=N(e^d)(\tau(x))$ by
Theorem~\ref{thm:wil-power-identity}. For (b): if $B$ is a nonconstant
coefficient-one monomial and $A\ne1$, then $c(B)=0$, so
$\operatorname{Pow}(A,B)=\operatorname{Mon}(A,B)$ is a nonconstant coefficient-one
monomial.
\end{proof}

\subsection{The two inputs}

\begin{theorem}[Wilkie~{\cite[Theorem~4.4 and \S5.1]{wilkie2000}};
(b): \leanlist{Wilkie.canonicalWilkieIndependence}]\label{thm:wil-I}
\leavevmode
\begin{enumerate}[label=\textup{(\alph*)}]
\item For every Wilkie enumeration, the functions $x,\tau_1(x),\tau_2(x),\dots$ on
  $\mathbb R_{>0}$ are algebraically independent over $\mathbb R$: if
  $Q\in\mathbb R[X_0,\dots,X_m]$ and $Q(\tau(x))=0$ for all $x>0$, then $Q=0$.
\item In particular this holds for the fixed enumeration.
\end{enumerate}
\end{theorem}

We use only~(b). Wilkie fixes a real-analytic function
$Y_1\colon\mathbb R_{>0}\to\mathbb R_{>0}$ whose derivatives are algebraically
independent over $\mathbb R$ (e.g.\ Euler's $\Gamma$, by H\"older's
theorem~\cite{holder1886}), and deduces from~\cite[Theorem~4.4]{wilkie2000} that
$Y_1,\tau_1\circ Y_1,\dots,\tau_m\circ Y_1$ are algebraically independent; this
gives~(a).

\begin{theorem}[Macintyre~\cite{macintyre1981};
\leanlist{Wilkie.originalTermIntegerToReal}]\label{thm:wil-M}
If $e,d$ are natural expressions with $e(m)=d(m)$ for all $m\in\mathbb Z_{>0}$, then
$e_{\mathbb R}=d_{\mathbb R}$ on $\mathbb R_{>0}$.
\end{theorem}

\subsection{The representing map}

\begin{lemma}[\leanlist{AlgebraicIndependence.natAeval\_injective,
Wilkie.canonicalWilkieIndependence}]\label{lem:wil-unique}
If $\rho,\rho'\in\mathbb N[X]$ represent the same function on $\mathbb R_{>0}$, then
$\rho=\rho'$.
\end{lemma}

\begin{proof}
Apply Theorem~\ref{thm:wil-I}(b) to $Q=\rho-\rho'$.
\end{proof}

\begin{theorem}[\leanlist{Wilkie.canonical\_raw\_eq\_of\_macintyre\_and\_wilkie,
NormalForm.FixedFamilyCertificate.semanticNF\_ofExpr, NormalForm.canonicalRaw\_represents,
NormalForm.FixedFamilyCertificate.toNormalFormPackage,
NormalForm.FixedFamilyCertificate.semanticNF\_injective}]
\label{thm:wil-P}
For $f\in\mathcal N$ put $P(f)=N(e)$, where $e$ is any natural expression defining $f$.
\begin{enumerate}[label=\textup{(\alph*)}]
\item $P(f)$ is well defined, $P(f)\ne0$, and
  \begin{equation}\label{eq:wil-represent}
  f(m)=P(f)(\tau(m))\qquad(m\in\mathbb Z_{>0}).
  \end{equation}
\item $P(1)=1$, $P(n)=X_0$, $P(f+g)=P(f)+P(g)$ and $P(fg)=P(f)P(g)$.
\item $P$ is injective; in particular $P(U)\ne1$ if $U\ne1$.
\end{enumerate}
\end{theorem}

\begin{proof}
(a) If $e$ and $d$ define $f$, then $e_{\mathbb R}=d_{\mathbb R}$ by
Theorem~\ref{thm:wil-M}, so $N(e)=N(d)$ by Theorem~\ref{thm:wil-normal-form} and
Lemma~\ref{lem:wil-unique}. Moreover $f(m)=e_{\mathbb R}(m)=N(e)(\tau(m))$. (b) holds
by Theorem~\ref{thm:wil-normal-form}(a). (c) If $P(f)=P(g)$, then $f=g$ by
\eqref{eq:wil-represent}.
\end{proof}

\section{Proofs of the main results}\label{sec:proofs}

For $Q\in\mathbb N[X]$ let $w(Q)=Q(1,1,\dots)$ be the sum of its coefficients. Then
$w\colon\mathbb N[X]\to\mathbb N$ is a semiring homomorphism, $w(X^\alpha)=1$ for every
coefficient-one monomial, and $w(Q)\ge1$ if $Q\ne0$.

\begin{lemma}[\leanlist{NormalForm.ExpressionNormalizerAssembly.NonconstantPowerStep.raw\_tower,
NormalForm.exists\_syntacticTower\_of\_isTower, NormalForm.FixedFamilyCertificate.semanticNF\_ofExpr}]
\label{lem:pf-tower}
For every tower $T$, $P(T)$ is a nonconstant coefficient-one monomial.
\end{lemma}

\begin{proof}
Let $\mathcal T'$ be the set of towers $T$ such that $P(T)$ is a nonconstant
coefficient-one monomial. Then $n\in\mathcal T'$, since $P(n)=X_0$. Let $T=U^{T'}$ with
$U\ne1$ and $T'\in\mathcal T'$, and let $e,d$ define $U,T'$. Then
$N(e)=P(U)\ne1$ by Theorem~\ref{thm:wil-P}(c), so $P(T)=N(e^d)$ is a nonconstant
coefficient-one monomial by Theorem~\ref{thm:wil-normal-form}(b), and $T\in\mathcal T'$.
By Definition~\ref{def:nt-tower}, $\mathcal T'$ contains all towers.
\end{proof}

\begin{lemma}[\leanlist{NormalForm.nf\_basis, NormalForm.basisExponent\_injective}]
\label{lem:pf-basis}
For every $b\in\mathcal B$ there is a unique $\alpha(b)$ with $P(b)=X^{\alpha(b)}$, and
$b\mapsto\alpha(b)$ is injective on $\mathcal B$.
\end{lemma}

\begin{proof}
If $b=T_1\cdots T_k$ with $P(T_i)=X^{\alpha_i}$ (Lemma~\ref{lem:pf-tower}), then
$P(b)=X^{\alpha_1+\dots+\alpha_k}$ by Theorem~\ref{thm:wil-P}(b), with $P(1)=X^0$.
Injectivity follows from Theorem~\ref{thm:wil-P}(c).
\end{proof}

\begin{proposition}[\leanlist{NormalForm.addAtomic\_of\_basis,
NormalPolynomial.weight\_one\_forbids\_add}]\label{prop:pf-atomic}
Every element of $\mathcal B$ is $+$-atomic.
\end{proposition}

\begin{proof}
If $b=G+H$ with $b\in\mathcal B$ and $G,H\in\mathcal N$, then $P(b)=P(G)+P(H)$ with
$P(G),P(H)\ne0$, and $P(b)$ is a coefficient-one monomial (Lemma~\ref{lem:pf-basis}).
Hence $1=w(P(b))=w(P(G))+w(P(H))\ge2$, a contradiction.
\end{proof}

\begin{proposition}[\leanlist{NormalForm.basisSum\_terms\_perm,
NormalPolynomial.monomialSum\_eq\_iff\_perm}]\label{prop:pf-unique}
If $b_1+\dots+b_r=b'_1+\dots+b'_s$ with all $b_i,b'_j\in\mathcal B$ and $r,s\ge1$,
then $r=s$ and $b'_j=b_{\sigma(j)}$ for a permutation $\sigma$ of $\{1,\dots,r\}$.
\end{proposition}

\begin{proof}
Applying $P$ gives $\sum_iX^{\alpha(b_i)}=\sum_jX^{\alpha(b'_j)}$ in $\mathbb N[X]$.
Comparing coefficients, the multisets $\{\alpha(b_i)\}$ and $\{\alpha(b'_j)\}$
coincide; since $\alpha$ is injective on $\mathcal B$, so do $\{b_i\}$ and $\{b'_j\}$.
\end{proof}

\begin{proof}[Proof of Theorem~\ref{thm:A}]
Part~(1) is Corollary~\ref{cor:nt-atoms-in-B} together with
Proposition~\ref{prop:pf-atomic}. In part~(2), existence is
Proposition~\ref{prop:nt-expansion} and uniqueness is
Proposition~\ref{prop:pf-unique}.
\end{proof}

\begin{proof}[Proof of Corollary~\ref{cor:B}]
If $f=1$, then $f^g=1$ is $+$-atomic. Let $f\ne1$. By Theorem~\ref{thm:A}(1),
$g\in\mathcal B$, and $g\ne1$ since $g$ is nonconstant; so $g$ is a nonempty product
of towers, and $f^g$ is a tower by Lemma~\ref{lem:nt-tower-power}, hence $+$-atomic by
Proposition~\ref{prop:pf-atomic}.
The second claim is the case $g=n$ (Example~\ref{ex:nt-atoms}).
\end{proof}

\begin{proof}[Proof of Corollary~\ref{cor:linind}]
Let $c_1,\dots,c_k\in\mathbb R$ with $\sum_ic_i(e_i)_{\mathbb R}=0$. By
Theorems~\ref{thm:wil-normal-form} and~\ref{thm:wil-P} and Lemma~\ref{lem:pf-basis},
$N(e_i)=P(b_i)=X^{\alpha(b_i)}$ represents $(e_i)_{\mathbb R}$. Hence
$Q=\sum_ic_iX^{\alpha(b_i)}$ satisfies $Q(\tau(x))=0$ for all $x>0$, and $Q=0$ by
Theorem~\ref{thm:wil-I}(b). The monomials $X^{\alpha(b_i)}$ are distinct by
Lemma~\ref{lem:pf-basis}, so all $c_i$ vanish.
\end{proof}

\section*{Declaration}

Multi-agent systems helped to prove some of the results and to formalize them.

\end{document}